\documentclass[12pt,a4paper]{article}
\usepackage[margin=26mm,top=25mm,bottom=24mm,headheight=27pt,headsep=13pt,footskip=29pt]{geometry}
\usepackage{amsmath,amssymb,amsthm,mathpazo,microtype,booktabs}
\usepackage{graphicx,fancyhdr,xcolor,tikz}
\usetikzlibrary{arrows.meta,calc}
\definecolor{ink}{HTML}{182F48}
\definecolor{teal}{HTML}{006862}
\definecolor{copper}{HTML}{AC4B28}
\definecolor{slate}{HTML}{445B74}
\definecolor{mist}{HTML}{EBF6F4}
\definecolor{sand}{HTML}{FCF0E7}
\definecolor{ruleblue}{HTML}{B1C9CD}
\usepackage[colorlinks=true,urlcolor=teal,linkcolor=teal,citecolor=teal,bookmarksopen=true,
pdftitle={Sharpness of Uchiyama's lemma and its harmonic analogue},
pdfauthor={Komla Domelevo, Stefanie Petermichl},
pdfsubject={Sharp constants for the Green potential embedding on the unit disk}]{hyperref}
\newcommand{\running}{THE SHARP CONSTANTS}
\newcommand{\sigil}{\begin{tikzpicture}[baseline=-.2ex,x=1pt,y=1pt]
\draw[ruleblue,line width=.5pt] (0,0) circle (5.4);
\draw[teal,line width=1.5pt] (10:5.4) arc (10:263:5.4);
\draw[copper,line width=1.5pt] (274:5.4) arc (274:359:5.4);
\fill[ink] (0,0) circle (1.35);\end{tikzpicture}}
\renewcommand{\headrule}{\hbox to\headwidth{\color{ruleblue}\leaders\hrule height .55pt\hfill}}
\newcommand{\D}{\mathbb D}
\newcommand{\T}{\mathbb T}
\newcommand{\E}{\mathbb E}
\newcommand{\R}{\mathcal R}
\newcommand{\dd}{\,d}
\newcommand{\one}{\mathbf 1}
\newcommand{\pa}{\partial}
\newcommand{\pb}{\bar\partial}
\newcommand{\PP}{\mathcal P}
\newcommand{\K}{\mathcal K}
\newcommand{\HH}{H_{\mathrm h}}
\newcommand{\HA}{H_{\mathrm a}}
\newcommand{\BH}{B_{\mathrm h}}
\newcommand{\BA}{B_{\mathrm a}}
\newcommand{\VH}{V_{\mathrm h}}
\newcommand{\VA}{V_{\mathrm a}}
\newcommand{\lead}[1]{\textbf{\color{teal}#1}\enspace}
\newcommand{\sect}[3]{\pdfbookmark[1]{#1 #2}{sec#1}%
{\color{teal}\sffamily\bfseries\large #1\hspace{.65em}}{\color{ink}\fontsize{19}{23}\selectfont\bfseries #3\par}\vspace{2pt}}
\newcommand{\heading}[4]{\renewcommand{\running}{#1}\sect{#2}{#3}{#4}}
\newcommand{\subheading}[3]{\renewcommand{\running}{#1}\pdfbookmark[2]{#2 #3}{sec#2}%
{\color{teal}\sffamily\bfseries\large #2\hspace{.65em}}{\color{ink}\fontsize{18}{22}\selectfont\bfseries #3\par}\vspace{2pt}}
\newcommand{\captext}[2]{\par\begingroup\small\color{slate}\setlength{\parskip}{2pt}\textsf{\textbf{\color{teal}Figure #1.}}\enspace #2\par\endgroup\vspace{2pt}}
\newcommand{\arx}[1]{\href{https://arxiv.org/abs/#1}{arXiv\,#1}}
\newcommand{\bref}[2]{\hyperlink{bib#1}{[#2]}}
\newcommand{\bibentry}[3]{\par\hypertarget{bib#1}{}\hangindent=3.8em\hangafter=1\makebox[3.8em][l]{\textbf{\color{slate}[#2]}}#3\par}
\begin{document}
\pagecolor{white}
\pdfbookmark[0]{Sharpness of Uchiyama's lemma and its harmonic analogue}{title}

{\centering
{\color{ink}\fontsize{25}{29}\selectfont\bfseries Sharpness of Uchiyama's lemma\\[2pt] and its harmonic analogue\par}
\vspace{7pt}
{\large Komla Domelevo\quad Stefanie Petermichl\par}
\vspace{-1pt}

{\small\itshape\color{slate}Julius-Maximilians-Universit\"at W\"urzburg\par}}
\vspace{7pt}

\begingroup\small\leftskip=9pt\rightskip=9pt
\lead{Abstract.} We prove the conjecture of Treil and Wick on the sharp constants in the Green potential embedding on the disk. The constants are $e$ for analytic functions and $4$ for real harmonic functions. 
\par\endgroup
\vspace{7pt}
\sect{1}{The two embeddings}{The two embeddings}
Let $\D$ be the unit disk, $\T=\partial\D$ and $\dd\sigma=d\theta/(2\pi)$. For a positive Borel measure $\alpha$ on $\D$, put
\[
 G(z,w)=\log\left|\frac{1-\bar w z}{z-w}\right|,\qquad
 M(z)=G\alpha(z)=\int_\D G(z,w)\dd\alpha(w).
\]
We call $\alpha$ admissible if $M(z)\le1$ for every $z\in\D$. Such a measure has no atoms, since $G(w,w)=+\infty$. The quantity to be estimated is
\begin{equation}
 \R_\alpha(g)=\int_\D |g(w)|^2\log\frac1{|w|}\dd\alpha(w).
 \label{defR}
\end{equation}
Write $H^2$ for the analytic Hardy space on $\D$ and $h^2_{\mathbb R}$ for the Poisson extensions of real $L^2(\T)$ functions. In both spaces $g^*$ denotes boundary values and $\|g^*\|_2^2=\int_\T |g^*|^2\dd\sigma$.

\begingroup\setlength{\fboxsep}{10pt}
\colorbox{mist}{\begin{minipage}{\dimexpr\linewidth-2\fboxsep\relax}
\setlength{\abovedisplayskip}{5pt}\setlength{\belowdisplayskip}{5pt}
\lead{Theorem.} Taking the supremum over admissible measures and nonzero functions, we have
\[
 \sup_{\alpha,\,f\in H^2}\frac{\R_\alpha(f)}{\|f^*\|_2^2}=e,
 \qquad
 \sup_{\alpha,\,u\in h^2_{\mathbb R}}\frac{\R_\alpha(u)}{\|u^*\|_2^2}=4.
\]
Both suprema are unchanged if the functions are polynomials of the respective types and the measures have nonnegative $C_c^\infty(\D)$ densities.
\end{minipage}}\par\endgroup

Treil and Wick conjectured both constants in \bref{TW}{TW, Remark 2.2}. The analytic upper bound appears also in \bref{PTW}{PTW, Corollary 1.2}. Fladung and Petermichl proved sharpness of $e$ for a balanced dyadic model in \bref{FP}{FP, Theorem 4}. For the exact Bellman function of the classical dyadic Carleson embedding, whose sharp constant is $4$, see Vasyunin and Volberg \bref{VV}{VV, Theorem 3}. The equality conditions in the two upper estimates stemming from supersolution Bellman functions give the multipliers for our examples. We iterate them on independent circles and realize the resulting finite construction on a single disk by separating frequencies. The same separation gives a uniform bound for the Green potential.
The difficulty on the disk is to retain the successive values of a function and at the same time control the potential at every point.


\heading{THE UPPER BOUNDS}{2}{The upper bounds}{The upper bounds}
In each upper bound we complete a square. The conditions for the two squares to vanish will guide our choice of examples.

\lead{The normalization.} With $\dd A$ denoting ordinary area and $\Delta=\pa_x^2+\pa_y^2$, we have $-\Delta_zG(z,w)=2\pi\delta_w$. For an admissible measure $\alpha$ this gives
\[
 -\Delta M=2\pi\alpha,\qquad \varphi=-M,\qquad -1\le\varphi\le0.
\]
In particular $\varphi$ is subharmonic. Conversely, let $-1\le\varphi\le0$ be subharmonic and put $\alpha=\Delta\varphi/(2\pi)$ in the sense of distributions. This positive measure is the Riesz measure of $\varphi$. By the Riesz decomposition theorem,
\[
 \varphi=H-G\alpha,
\]
where $H$ is the least harmonic majorant of $\varphi$. Since zero is a harmonic majorant, $H\le0$. Hence
\[
 G\alpha=H-\varphi\le-\varphi\le1.
\]
This identifies the analytic inequality with the bounded subharmonic formulation of Uchiyama's lemma.

\lead{The two Bellman functions.} We use the functions appearing, for example, in \bref{TW}{TW, Theorem 2.1 and Remark 2.2}. In our normalization they are
\[
  \BH(x,t)=\frac{x^2}{1+t}\quad(x\in\mathbb R),\qquad
  \BA(x,t)=e^{-t}|x|^2\quad(x\in\mathbb C),
\]
where $0\le t\le1$. For the moment suppose that $M$ is smooth.

\lead{Real harmonic functions.} Set $v=1+M$ and $\VH=\BH(u,M)=u^2/v$. Since $\Delta u=0$ and $\nabla v=\nabla M$, we obtain
\begin{align*}
 \Delta\VH
 &=\frac{2|\nabla u|^2}{v}-\frac{4u}{v^2}\nabla u\cdot\nabla M
   +\frac{2u^2}{v^3}|\nabla M|^2-\frac{u^2}{v^2}\Delta M\\
 &=\frac2v\left|\nabla u-\frac u v\nabla M\right|^2
       +\frac{u^2}{v^2}(-\Delta M)\\
 &\ge\frac14 u^2(-\Delta M).
\end{align*}

\lead{Analytic functions.} Set $\VA=\BA(f,M)=e^{-M}|f|^2$ and $\pa=(\pa_x-i\pa_y)/2$. Since $\pb f=\pa\bar f=0$, we have
\begin{align*}
 \pa\VA&=e^{-M}\bar f\,(f'-f\pa M),\\
 \pb(e^{-M}\bar f)&=e^{-M}\overline{(f'-f\pa M)},\\
 \pb(f'-f\pa M)&=-f\,\pb\pa M.
\end{align*}
Multiplying out and using $\Delta=4\pb\pa$ gives
\begin{align*}
 \Delta\VA&=4e^{-M}|f'-f\pa M|^2+e^{-M}|f|^2(-\Delta M)\\
 &\ge e^{-1}|f|^2(-\Delta M).
\end{align*}


\subheading{GREEN'S FORMULA}{2.1}{Green's formula and the logarithmic singularity}
For $0<r<1$, Green's formula at the origin reads
\begin{equation}
 \frac1{2\pi}\int_{|w|<r}\log\frac r{|w|}\,\Delta V(w)\dd A(w)
   =\int_\T V(r\zeta)\dd\sigma(\zeta)-V(0).
 \label{green}
\end{equation}
For $(g,V,C)=(u,\VH,4)$ or $(f,\VA,e)$, the two calculations give
\[
  0\le V\le |g|^2,\qquad
  \Delta V\ge\frac1C|g|^2(-\Delta M).
\]
Using $-\Delta M=2\pi\alpha$ and then \eqref{green}, we obtain
\begin{align*}
 \frac1C\int_{|w|<r}|g(w)|^2\log\frac r{|w|}\dd\alpha(w)
 &\le\frac1{2\pi}\int_{|w|<r}\log\frac r{|w|}\,\Delta V(w)\dd A(w)\\
 &=\int_\T V(r\zeta)\dd\sigma(\zeta)-V(0)\\
 &\le\int_\T |g(r\zeta)|^2\dd\sigma(\zeta)\\
 &\le\|g^*\|_2^2 .
\end{align*}

\lead{Removing the smoothness assumption.} Keep $r$ fixed. Let $\eta_\delta$ be a smooth nonnegative approximate identity supported in $|w|<\delta$, where $\delta<1-r$. In a neighbourhood of $\overline{r\D}$ we have
\begin{align*}
 M_\delta&=M*\eta_\delta,\qquad 0\le M_\delta\le1,\\
 -\Delta M_\delta&=(-\Delta M)*\eta_\delta=2\pi(\alpha*\eta_\delta).
\end{align*}
The preceding argument is local to this neighbourhood. It gives the same estimate with $(\alpha*\eta_\delta)\dd A$ in place of $\dd\alpha$.

To pass to the limit by weak convergence we first remove the logarithmic singularity at the origin. For $K>0$ put
\[
 \ell_{r,K}(w)=\min\left\{K,\log^+\frac r{|w|}\right\},
 \qquad \ell_{r,K}(0)=K .
\]
The truncation only decreases the integral. Thus
\[
 \int_{|w|<r}|g(w)|^2\ell_{r,K}(w)(\alpha*\eta_\delta)(w)\dd A(w)
 \le C\|g^*\|_2^2 .
\]
Since $\ell_{r,K}$ vanishes at $|w|=r$, the function $|g|^2\ell_{r,K}$ is continuous and compactly supported in $\D$. Letting $\delta\downarrow0$ gives
\[
 \int_\D |g(w)|^2\ell_{r,K}(w)\dd\alpha(w)\le C\|g^*\|_2^2 .
\]
By monotone convergence, first in $K$ and then as $r\uparrow1$, we get $\R_\alpha(g)\le C\|g^*\|_2^2$.


\heading{THE AVAILABLE POTENTIAL}{3}{Payment and redistribution}{Payment and redistribution}
The terms we retained in the upper estimate tell us where to get paid. The terms we discarded tell us how to get back there.

\lead{Where to get paid.} Both inequalities
\[
  \frac1{(1+M)^2}\ge\frac14,\qquad e^{-M}\ge e^{-1}
\]
are sharp at $M=1$. Both coefficients multiply $|g|^2(-\Delta M)$. We would therefore like $\alpha$ to charge points inside the disk where its Green potential is close to one.

\lead{What is available?} 
Before constructing the measure on the disk, we describe a finite model. As in the dyadic Carleson embedding theorem, we think of the available potential at any given stage as the conditional expectation of the sum of all coefficients still to be spent, including the present one. We will verify this interpretation in \eqref{budget}.

\lead{Redistribution.} We want to return to one while preserving the mean $p$. On an auxiliary circle $(\T,\sigma)$ let $Y(\zeta)$ be the potential available at the next step. We give it just two values, zero and one. Choosing an arc $E$ of normalized length $p$, we set
\[
 E=\{e^{i\theta}:0<\theta<2\pi p\},\qquad
 Y(\zeta)=\one_E(\zeta),\qquad \int_\T Y\dd\sigma=p .
\]
We write $m$ for the Poisson extension of $Y$ on this auxiliary disk. Thus $m(0)=p$ and $m^*(\zeta)=Y(\zeta)$ almost everywhere.
\begin{center}
\begin{tikzpicture}[x=1cm,y=1cm,font=\small,>=Stealth]
 \node[ink] at (-4.65,.19) {$1$};
 \node[slate,font=\footnotesize] at (-4.65,-.33) {available};
 \draw[slate,->] (-4.13,.19)--node[above,ink] {spend $h$} (-1.68,.19);
 \draw[teal,line width=2.3pt] (1.36,0) arc(0:270:1.36);
 \draw[copper,line width=2.3pt] (0,-1.36) arc(270:360:1.36);
 \foreach \a in {0,270}{\filldraw[fill=white,draw=slate,thin] (\a:1.36) circle(1.7pt);}
 \fill[ink] (0,0) circle(1.7pt);
 \node[ink] at (-.17,-.30) {$m(0)=p$};
 \node[teal] at (-.52,.62) {$E$};
 \node[copper] at (.65,-.79) {$E^c$};
 \draw[teal,thick] (49:1.36)--(1.73,.91)--(2.15,.91);
 \draw[copper,thick] (-39:1.36)--(1.73,-.71)--(2.15,-.71);
 \node[anchor=west,teal] at (2.31,.91) {$Y(\zeta)=1$};
 \node[anchor=west,teal] at (5.00,.91) {continue};
 \node[anchor=west,copper] at (2.31,-.71) {$Y(\zeta)=0$};
 \node[anchor=west,copper] at (5.00,-.71) {stop};
 \node[anchor=west,slate,font=\footnotesize] at (2.31,.42) {probability $p$};
 \node[anchor=west,slate,font=\footnotesize] at (2.31,-1.20) {probability $h$};
\end{tikzpicture}
\end{center}
\vspace{-5pt}
\captext{1}{One redistribution, drawn for $p=3/4$. The two colours mark arcs of the boundary. The centre value is the average of $Y$ over the whole circle.}

The harmonic function $m$ describes a single redistribution on an auxiliary disk. 


\subheading{THE EQUALITY CONDITIONS}{3.1}{How should the function change?}
The first disk starts with $x=1$. We use the letter $x$ because we want to repeat the same construction at each step. A boundary value on the continuing arc of one disk will become the centre value on the next.

During a redistribution the remaining potential $p$ at the centre becomes $Y(\zeta)$ on the boundary. We seek a multiplier $H$ with $H(0)=1$, so that the function changes from $x$ to $xH^*(\zeta)$. We read off the desired relation between these two changes from the squares in Section~2.

\lead{The harmonic square.} On the auxiliary disk we use $m$ in place of $M$. The expression inside the first square can be written as
\begin{align*}
 \nabla u-\frac{u}{1+m}\nabla m
 &=(1+m)\left(\frac{\nabla u}{1+m}
             -\frac{u\,\nabla m}{(1+m)^2}\right)\\
 &=(1+m)\nabla\left(\frac{u}{1+m}\right).
\end{align*}
Thus the square vanishes if $u/(1+m)$ is constant. At the centre, where $u(0)=x$ and $m(0)=p$, the value of this constant must be
\[
 \frac{u(0)}{1+m(0)}=\frac{x}{1+p}.
\]

\lead{The analytic square.} Where $f\ne0$, analyticity gives $\pa\log|f|^2=f'/f$. Hence
\begin{align*}
 f'-f\pa m
 &=f\left(\frac{f'}f-\pa m\right)\\
 &=f\pa\big(\log|f|^2-m\big).
\end{align*}
Here we want $\log|f|^2-m$ to be constant. Its value at the centre must be
\[
 \log|f(0)|^2-m(0)=\log|x|^2-p.
\]

\lead{From the centre to the boundary.} In each case we want the quantity in question to be constant throughout the auxiliary disk. Its boundary values must therefore agree with its value at the centre. For almost every $\zeta\in\T$ this requires
\begin{align*}
 \frac{x\HH^*(\zeta)}{1+Y(\zeta)}&=\frac{x}{1+p},\\
 \log|x\HA^*(\zeta)|^2-Y(\zeta)&=\log|x|^2-p .
\end{align*}
For $x\ne0$ we can cancel the starting value. We obtain
\begin{equation}
 \HH^*(\zeta)=\frac{1+Y(\zeta)}{1+p},\qquad
 \log|\HA^*(\zeta)|^2=Y(\zeta)-p .
 \label{split}
\end{equation}


\subheading{THE TWO MULTIPLIERS}{3.2}{Constructing the two factors}
The boundary conditions \eqref{split} determine the harmonic multiplier on the circle. For the analytic multiplier they prescribe only the modulus. The same harmonic function $m$ will give us both factors.

\lead{The harmonic factor.} Let $P_z(\zeta)=(1-|z|^2)/|\zeta-z|^2$ be the Poisson kernel. Taking the Poisson extension of the first boundary value in \eqref{split}, we find
\begin{align*}
 \HH(z)
 &=\int_\T P_z(\zeta)\,\frac{1+Y(\zeta)}{1+p}\dd\sigma(\zeta)\\
 &=\frac1{1+p}\left(1+\int_\T P_z(\zeta)Y(\zeta)\dd\sigma(\zeta)\right)\\
 &=\frac{1+m(z)}{1+p}.
\end{align*}
Since $m(0)=p$, we have $\HH(0)=1$.

\lead{The analytic factor.} We use the function $m$ once again. We want
\[
 \log|\HA(z)|^2=m(z)-p .
\]
The right hand side is harmonic and vanishes at zero. Since $|e^F|^2=e^{2\operatorname{Re}F}$, we choose an analytic function $F$ such that
\[
 \operatorname{Re} F=\frac{m-p}{2},\qquad F(0)=0 .
\]
Indeed, $(m-p)/2$ has a harmonic conjugate on the disk, and we choose its additive constant so that the conjugate vanishes at zero. Putting $\HA=e^F$, we get $\HA(0)=1$ and
\[
 \log|\HA(z)|^2=\log|e^{F(z)}|^2=2\operatorname{Re}F(z)=m(z)-p.
\]

\lead{An explicit formula.} The analytic function $(\zeta+z)/(\zeta-z)$ has real part $P_z(\zeta)$. Subtracting its value at zero and using $\sigma(E)=p$ gives
\begin{align*}
 F(z)
 &=\frac12\int_E\left(\frac{\zeta+z}{\zeta-z}-1\right)\dd\sigma(\zeta)\\
 &=\frac1{2\pi}\int_0^{2\pi p}\frac{z e^{-it}}{1-z e^{-it}}\dd t\\
 &=\frac{\log(1-e^{-2\pi ip}z)-\log(1-z)}{2\pi i}.
\end{align*}
Here we used $\frac{d}{dt}\log(1-ze^{-it})=ize^{-it}/(1-ze^{-it})$ and the branch on the right half-plane with $\log 1=0$.

Both factors are bounded since $0\le m\le1$. Their boundary values satisfy \eqref{split} almost everywhere and have mean one. Throughout the auxiliary disk we have
\[
 \frac{\HH(z)}{1+m(z)}=\frac1{1+p},\qquad
 \log|\HA(z)|^2-m(z)=-p .
\]


\subheading{EQUALITY IN ONE STEP}{3.3}{What does a payment cost?}
In passing from the centre to a point $\zeta$ of the auxiliary circle, the available amount changes from $p$ to $Y(\zeta)$. The two possibilities in \eqref{split} are
\[
\begin{array}{@{}lcccc@{}}
 \toprule
  & Y(\zeta) &Y(\zeta)-p &\HH^*(\zeta)&|\HA^*(\zeta)|^2\\
 \midrule
 \zeta\in E\quad\text{(continue)} &1&h&\dfrac{2}{1+p}&e^h\\[6pt]
 \zeta\in E^c\quad\text{(stop)} &0&-p&\dfrac{1}{1+p}&e^{-p}\\[3pt]
 \bottomrule
\end{array}
\]
Knowing which arc contains $\zeta$ determines the available potential in either case. In the analytic case the phase of the multiplier still depends on the point $\zeta$.

\lead{Redistribution is exact.} Both squares from Section~2 vanish throughout the auxiliary disk. To see the effect on the two Bellman functions, substitute the factors we have just constructed. This gives
\begin{align*}
 \BH(x\HH(z),m(z))
 &=\frac{|x|^2}{1+m(z)}\left(\frac{1+m(z)}{1+p}\right)^2
 =|x|^2\frac{1+m(z)}{(1+p)^2},\\
 \BA(x\HA(z),m(z))
 &=|x|^2 e^{-m(z)}e^{m(z)-p}
 =|x|^2 e^{-p}.
\end{align*}
The first expression is harmonic and the second constant. Thus for either pair $(B,H)$ the mean value property gives
\[
 \int_\T B\big(xH^*(\zeta),Y(\zeta)\big)\dd\sigma(\zeta)=B(x,p).
\]

\lead{Why take small payments?} We have yet to account for the move from $1$ to $p$, during which $x$ stays fixed. To compare the increase in $B$ with the payment $h|x|^2$, multiply by the corresponding constant in Section~2. We get
\begin{align*}
 4\big(\BH(x,p)-\BH(x,1)\big)
 &=4|x|^2\left(\frac1{2-h}-\frac12\right)
 =\frac{2h}{2-h}|x|^2,\\
 e\big(\BA(x,p)-\BA(x,1)\big)
 &=e|x|^2\big(e^{-p}-e^{-1}\big)
 =(e^h-1)|x|^2 .
\end{align*}
The two excesses over the payment are therefore
\[
 \frac{h^2}{2-h}|x|^2\qquad\text{and}\qquad
 (e^h-1-h)|x|^2.
\]
Both are of order $h^2|x|^2$. Thus the relative loss in an ordinary payment tends to zero with $h$. We next arrange that the final payment has negligible effect.


\subheading{THE FINITE CONSTRUCTION}{3.4}{Iteration and stopping}
Take $n$ independent angles with law $\sigma$. Write $\E$ for their joint average and $\E_j$ for the average over the angles after $j$. Choose either $H^*=\HH^*$ or $H^*=\HA^*$ for the entire construction. For $\zeta_k=e^{i\theta_k}$ put
\[
 H_k=H^*(\zeta_k),\qquad Y_k=Y(\zeta_k)=\one_E(\zeta_k).
\]
The multiplier $H_k$ tells us how the function value changes. The indicator $Y_k$ tells us whether we may continue after this change.

\begin{center}
\begin{tikzpicture}[x=1cm,y=1cm,>=Stealth,font=\small]
 \foreach \xc/\yc/\r in {0/0/1.35,4.0/1.00/.78,4.0/-1.00/.78}{
   \begin{scope}[shift={(\xc,\yc)}]
     \draw[teal,line width=1.8pt] (\r,0) arc(0:270:\r);
     \draw[copper,line width=1.8pt] (0,-\r) arc(270:360:\r);
     \fill[ink] (0,0) circle(1.65pt);
   \end{scope}}
 \node[ink] at (0,-.34) {$1$};
 \node[teal] at (-.6,.59) {$E$};
 \filldraw[fill=ink,draw=white] (66:1.35) circle(2.5pt);
 \filldraw[fill=ink,draw=white] (11:1.35) circle(2.5pt);
 \node[anchor=south,teal] at (66:1.37) {$\zeta_1$};
 \node[anchor=south west,teal] at (11:1.35) {$\zeta'_1$};
 \draw[->,slate] (66:1.38) to[out=5,in=174] (3.86,1);
 \draw[->,slate] (11:1.39) to[out=-46,in=179] (3.86,-1);
 \node[anchor=west] at (5.16,1.00) {centre value $H^*(\zeta_1)$};
 \node[anchor=west] at (5.16,-1.00) {centre value $H^*(\zeta'_1)$};
 \node[anchor=east,copper] at (-1.5,-1.72) {stop};
 \draw[copper,thin] (-1.52,-1.48)--(.30,-1.48)--(-49:1.35);
\end{tikzpicture}
\end{center}
\vspace{-6pt}
\captext{2}{A fresh disk starts at every point of the continuing arc. Two are shown. Each inherits its centre value from the first boundary and uses a new angle $\theta_2$.}

\lead{The first two steps.} Start with $X_0=1$. Then $X_1=H_1$. If $\zeta_1\in E$, the next disk carries the function $H_1H(z)$, whose centre value is $H_1$. If we have stopped, we keep the value $H_1$. Thus
\[
 X_2=\begin{cases}
 H_1H_2,&\zeta_1\in E,\\
 H_1,&\zeta_1\notin E
 \end{cases}
 \quad=H_1+Y_1H_1(H_2-1).
\]
\lead{The general step.} Set $I_0=1$ and $I_j=Y_1\cdots Y_j$. Then $I_j=1$ precisely when all of the first $j$ angles have landed in $E$. We decide whether to use the $j$th multiplier from the \emph{preceding} outcomes,
\[
 X_j=X_{j-1}+I_{j-1}X_{j-1}(H_j-1).
\]
In particular we multiply on the very step at which we exit. Since $I_{k-1}X_{k-1}=\prod_{a<k}(Y_aH_a)$, summing the increments gives
\begin{equation}
 X_j=1+\sum_{k=1}^j(H_k-1)\prod_{a<k}(Y_aH_a) .
 \label{value}
\end{equation}
The mean of $H_j$ in its own angle is one.
Hence $\E_{j-1}X_j=X_{j-1}$, and iteration gives
\[
 X_j=\E_j X_n,\qquad \E X_j=1 .
\]
Thus $(X_j)_{j=0}^n$ is a martingale with respect to the
filtration generated by the successive angles.


\subheading{THE CARLESON CONDITION}{3.5}{Payments and the available potential}
At time $j<n$ we collect $h|X_j|^2$ if we are still active. At time $n$ we spend all that remains. The coefficient $a_j$ and the resulting payment are
\[
 w_j=\begin{cases}h,&0\le j<n,\\1,&j=n,\end{cases}
 \qquad a_j=w_j I_j,\qquad
 \text{payment at time }j=a_j|X_j|^2 .
\]
Thus $I_{j-1}$ decides whether we reach a new value $X_j$, while $I_j$ decides whether we get paid on that value. For two redistributions the total payment along a path is
\[
 h+hY_1|H_1|^2+Y_1Y_2|H_1H_2|^2 .
\]
\begin{center}
\begin{tikzpicture}[x=1cm,y=1cm,>=Stealth,font=\small]
 \tikzset{go/.style={->,teal,thick},stop/.style={->,copper,thick},value/.style={draw=teal!55,fill=mist,rounded corners=3pt,minimum width=1.74cm,minimum height=.77cm},frozen/.style={fill=sand,draw=copper!50,rounded corners=3pt,minimum height=.77cm,minimum width=1.74cm}}
 \node[value] (x) at (0,0) {$1$};
 \node[value] (y) at (4.5,0) {$H_1$};
 \node[value] (z) at (9,0) {$H_1 H_2$};
 \node[frozen] (t) at (4.5,-1.38) {$H_1$};
 \node[frozen] (s) at (9,-1.38) {$H_1 H_2$};
 \draw[go] (x.east)--node[above]{$p$}(y.west);
 \draw[go] (y.east)--node[above]{$p$}(z.west);
 \draw[stop] (x.south east)--node[pos=.55,above right=-1pt]{$h$}(t.west);
 \draw[stop] (y.south east)--node[pos=.55,above right=-1pt]{$h$}(s.west);
 \node[teal,above] at (0,.44) {$a_0=h$};
 \node[teal,above] at (4.5,.44) {$a_1=h$};
 \node[teal,above] at (9,.44) {$a_2=1$};
 \node[copper,anchor=west] at (10.06,-1.38) {exit};
 \node[copper,anchor=west] at (5.50,-1.38) {exit};
\end{tikzpicture}
\end{center}
\vspace{-5pt}
\captext{3}{The two-step construction. Edges carry probabilities. At an exit we keep the value in the lower box, while all further payments vanish.}

\lead{The available potential.} With the first $j$ angles fixed, average the sum of the coefficients still to be used, including $a_j$. For $i\ge j$ independence gives
\[
 \E_j I_i=I_j\,\E_j(Y_{j+1}\cdots Y_i)=I_j p^{i-j}.
\]
Recalling that $h=1-p$, we obtain
\begin{align}
 M_j:=\E_j\sum_{i=j}^n a_i
 &=I_j\left(h\sum_{k=0}^{n-j-1}p^k+p^{n-j}\right)\notag\\
 &=I_j(1-p^{n-j}+p^{n-j})=I_j\le1 .\label{budget}
\end{align}
The geometric sum is empty at $j=n$. In particular $M_0=1$, even though the sum of the coefficients along the upper path in Figure~3 is $2h+1$.



\subheading{THE TWO QUOTIENTS}{3.6}{How the constants appear}
We compare the expected sum of the payments with the squared norm of the final function,
\[
 R_n=\E\sum_{j=0}^n a_j|X_j|^2,\qquad F_n=\E|X_n|^2 .
\]
We compute $R_n$ by the time of payment and $F_n$ by the time of first exit.

\lead{One step.} Let $q$ and $b$ be the contributions of the continuing arc and the stopping arc to the mean square of the multiplier,
\[
 q=\int_E|H^*(\zeta)|^2\dd\sigma(\zeta),\qquad
 b=\int_{E^c}|H^*(\zeta)|^2\dd\sigma(\zeta).
\]
Multiplying the squared moduli in Section~3.3 by the arc lengths $p$ and $h$ gives
\[
\begin{array}{@{}lccc@{}}
 \toprule
 &q\ \text{(continue)}& b\ \text{(exit)} & h/b\\
 \midrule
 \text{Real harmonic} & p\left(\dfrac{2}{1+p}\right)^2
 & h\left(\dfrac{1}{1+p}\right)^2 &(1+p)^2\\[6pt]
 \text{Analytic} & p e^h & h e^{-p}& e^p\\[2pt]
 \bottomrule
\end{array}
\]

\lead{After $j$ continuations.} Independence gives
\[
 \E(I_j|X_j|^2)
 =\E\prod_{k=1}^j\big(Y_k|H_k|^2\big)
 =\prod_{k=1}^j\E(Y_k|H_k|^2)=q^j .
\]
For $j<n$ we collect $h$ times this amount in expectation. If the first exit is at step $j+1$, the final value is $X_jH_{j+1}$. These paths contribute to $F_n$ the amount
\begin{align*}
 \E\big(I_j|X_j|^2(1-Y_{j+1})|H_{j+1}|^2\big)
 &=\E(I_j|X_j|^2)\,\E\big((1-Y_{j+1})|H_{j+1}|^2\big)\\
 &=q^j b .
\end{align*}
The terminal payment and the contribution of the no-exit event to $F_n$ are both $\E(I_n|X_n|^2)=q^n$. Thus the same geometric sum $S_n=\sum_{j=0}^{n-1}q^j$ occurs twice,
\begin{equation}
 \begin{aligned}
 R_n&=h+hq+\cdots+hq^{n-1}+q^n=hS_n+q^n,\\
 F_n&=b+bq+\cdots+bq^{n-1}+q^n=bS_n+q^n .
 \end{aligned}\label{finite}
\end{equation}
In the harmonic case $1-q=((1+p)^2-4p)/(1+p)^2=h^2/(1+p)^2>0$. In the analytic case $\log q=\log(1-h)+h<0$. For fixed $h$ the common terminal term therefore vanishes in the limit, and
\begin{equation}
 \frac{R_n}{F_n}=\frac{h+q^n/S_n}{b+q^n/S_n}
 \ \xrightarrow[n\to\infty]{}\ \frac hb
 =\begin{cases} (2-h)^2&\text{in the harmonic case},\\
                 e^{1-h}&\text{in the analytic case}.
   \end{cases}\label{ratio}
\end{equation}
If instead we let $h\downarrow0$ with $n$ fixed, both sums in \eqref{finite} tend to one.\par
The sharp constants thus come with rather unattractive payment terms. We first let $n\to\infty$ and then $h\downarrow0$, obtaining $4$ and $e$, respectively.


\heading{THE PASSAGE TO ONE DISK}{4}{From many angles to one}{From many angles to one}
We now replace all the auxiliary disks by a single disk. Its boundary values must reproduce $X_n$, while its interior values must recover the earlier averages $X_j$ on which we collected the payments in \eqref{finite}.

We give step $k$ the angle $L^k\theta$. At a suitable radius the later steps will average out.

\lead{Finite Fourier series.} Fix $h$ and $n$. We approximate $Y$ and the chosen boundary multiplier $H^*$ separately. Take the Fej\'er kernel of degree $N\ge1$ and put
\[
 K_N(t)=\frac{1}{N+1}\left|\sum_{k=0}^N e^{ikt}\right|^2,\qquad
 A=K_N*Y,\qquad P=K_N*H^* .
\]
Positivity and normalization of $K_N$ give
\[
 0\le A\le1,\qquad \int_\T A\dd\sigma=p,\qquad \int_\T P\dd\sigma=1 .
\]
The Fej\'er multiplier is $(1-|k|/(N+1))_+$ at frequency $k$. For the harmonic factor $P-1$ is real with mean zero. For the analytic factor the mean value property gives, for $k\ge1$,
\[
 \widehat{H^*}(-k)=\int_\T \zeta^k H^*(\zeta)\dd\sigma(\zeta)=(z^kH(z))\big|_{z=0}=0.
\]
Thus every frequency of $P-1$ is strictly positive.

\lead{Preserving the increments.}
With $A_k=A(\theta_k)$ and $P_k=P(\theta_k)$ we make the
replacements directly in \eqref{value} and in $a_j$, setting
\[
 U_j=1+\sum_{k=1}^j(P_k-1)\prod_{a<k}(A_aP_a),\qquad
 d_j=w_j\prod_{k=1}^j A_k .
\]
For example, the first two steps give
\[
 U_1=P_1,\qquad U_2=P_1+A_1P_1(P_2-1).
\]
Averaging in the second angle recovers $U_1$.
Since $P$ has mean one, each increment has mean zero in its
last angle, so $(U_j)_{j=0}^n$ is again a martingale.
In particular,
\[
 \E_j U_n=U_j,\qquad \E U_j=1.
\]
As $N\to\infty$, $A\to Y$ and $P\to H^*$ almost everywhere,
with uniform bounds. By dominated convergence on $\T^n$,
\begin{equation}
 F_{n,N}:=\E|U_n|^2\longrightarrow F_n,\qquad
 R_{n,N}:=\E\sum_{j=0}^n d_j|U_j|^2
 \longrightarrow R_n .
 \label{fejer}
\end{equation}
The conditional sum in \eqref{budget} survives this
approximation exactly. Indeed,
\[
 \E_j\sum_{i=j}^n d_i
 =\left(\prod_{k=1}^j A_k\right)
  \left(h\sum_{k=0}^{n-j-1}p^k+p^{n-j}\right)
 =\prod_{k=1}^j A_k\le1 .
\]
In particular $\sum_{j=0}^n\E d_j=1$ for every $N$.


\subheading{FREQUENCY SEPARATION}{4.1}{Which averages survive the substitution?}
Fix $N$. Following the frequency separation argument of \bref{Bou}{B}, take an integer $L>5N$ and put
\[
 D_L Q(\theta)=Q(L\theta,L^2\theta,\ldots,L^n\theta).
\]
For $n>1$ the curve of substitution has product measure zero. This is why we first approximated on $\T^n$. We now need only an identity for trigonometric polynomials of bounded degree.

\lead{The zero frequency.} A monomial with frequencies $(\nu_1,\ldots,\nu_n)$ becomes a single exponential with frequency
\[
 \ell=\sum_{a=1}^n\nu_a L^a .
\]
Suppose $|\nu_a|<L$ for every $a$ and $\ell=0$. Dividing by $L$ gives
\[
 \nu_1+L\sum_{a=2}^n\nu_a L^{a-2}=0 .
\]
Thus $L$ divides $\nu_1$ and $|\nu_1|<L$, so $\nu_1=0$. Repeating gives $\nu_2=\cdots=\nu_n=0$. No nonconstant monomial has become constant.

In any one angle, $U_j$ has degree at most $2N$ because of the product $A_aP_a$. The corresponding bounds for $d_j$, $|U_n|^2$ and $d_j|U_j|^2$ are $N$, $4N$ and $5N$. Thus
\begin{equation}
 \int_\T D_LQ\dd\sigma=\E Q
 \quad\text{for }Q=d_j,\quad |U_n|^2,\quad d_j|U_j|^2 .\label{means}
\end{equation}

\lead{The sign of a frequency.} Even for the analytic multiplier, the earlier factors $A_a$ introduce negative frequencies. Why do these cause no difficulty? In each monomial of $U_k-U_{k-1}$ the last frequency $\nu_k$ comes from $P_k-1$, so $\nu_k\ne0$. All earlier angles together contribute at most
\[
 \left|\frac{\ell}{L^k}-\nu_k\right|
 \le 2N\sum_{a=1}^{k-1}L^{a-k}
 \le\frac{2N}{L-1}\le\frac25 .
\]
Since $1\le|\nu_k|\le N$, the sign of $\ell$ is the sign of $\nu_k$, and
\begin{equation}
 \tfrac12 L^k\le|\ell|\le 4N L^k . \label{band}
\end{equation}

Let $g_L$ be the Poisson extension of $D_L U_n$. For the harmonic factor the boundary polynomial is real, so $g_L$ is a real harmonic polynomial. For the analytic factor each $\nu_k$ above is positive, so $g_L$ is an analytic polynomial. In either case \eqref{means} gives the denominator exactly,
\[
 \|g_L^*\|_2^2=\int_\T D_L(|U_n|^2)\dd\sigma=F_{n,N}.
\]


\subheading{RADIAL SAMPLING}{4.2}{One radius for each step}
To recover \(U_j\) we want to keep the first \(j\) increments of \(U_n\) and suppress all the others. On the product of circles, averaging over the last \(n-j\) angles did precisely this. On a single disk, evaluation of the Poisson extension at a suitably chosen radius will play the role of the conditional expectation \(\mathbb E_j\), up to an error tending uniformly to zero as \(L\to\infty\).

Recall that \(g_L\) is the Poisson extension of the boundary polynomial \(D_LU_n\). The Poisson extension of a single Fourier mode \(e^{i\ell\theta}\), evaluated at radius \(r=e^{-s}\), is
\[
r^{|\ell|}e^{i\ell\theta}
=e^{-s|\ell|}e^{i\ell\theta}.
\]
Thus, moving into the disk leaves frequencies much smaller than \(1/s\) almost unchanged, while strongly damping frequencies much larger than \(1/s\). We would therefore like to place \(1/s_j\) between the frequencies of the last step to be retained and those of the first step to be suppressed.
For $1<j<n$, \eqref{band} shows that the last step to be retained has frequencies of size $L^j$ and the first step to be removed has frequencies of size $L^{j+1}$, up to factors depending on $N$. For \(j=0\), only the constant term is to be retained. The same choice \(s_0=L^{-1/2}\) suppresses all nonconstant frequencies, since \(s_0L=\sqrt L\to\infty\). This suggests placing $1/s_j$ at the geometric mean of the two scales,
\[
 \frac1{s_j}=\sqrt{L^jL^{j+1}},\qquad
 s_j=L^{-j-1/2},\qquad r_j=e^{-s_j}\quad(0\le j\le n).
\]
Thus $L^j s_j=L^{-1/2}$ while $L^{j+1}s_j=L^{1/2}$.
\begin{center}
\begin{tikzpicture}[x=1cm,y=1cm,font=\small,>=Stealth]
 \fill[mist] (0,0) rectangle (4.25,2.14);
 \fill[sand] (7.75,0) rectangle (12,2.14);
 \draw[ruleblue] (0,2)--(12,2);
 \draw[slate,->] (0,-.02)--(12.7,-.02);
 \draw[slate,->] (0,0)--(0,2.48);
 \draw[slate,dashed] (6,0)--(6,2.2);
 \draw[ink,very thick,samples=140,domain=0:12,smooth,variable=\x]
 plot (\x,{2*exp(-exp((\x-6)*0.921034))});
 \fill[teal] (1,1.9801) circle(2.2pt);
 \fill[copper] (11,0) circle(2.2pt);
 \fill[ink] (6,.73576) circle(2.2pt);
 \node[anchor=east] at (-.08,2) {$1$};
 \node[anchor=west,ink] at (6.1,1.72) {$e^{-|\ell|s_j}$};
 \node[teal] at (2.18,.88) {earlier modes};
 \node[copper] at (9.94,.88) {later modes};
 \node[anchor=west,ink] at (6.1,.77) {$e^{-1}$};
 \foreach \x/\lab in {1/{L^j},6/{1/s_j},11/{L^{j+1}}}{
   \draw[ink] (\x,-.13)--(\x,0);
   \node[below] at (\x,-.12) {$\lab$};}
 \node[right] at (12.65,-.02) {$|\ell|$};
\end{tikzpicture}
\end{center}
\vspace{-5pt}
\captext{4}{Radial attenuation on a logarithmic frequency axis, illustrated for $L=10^4$. At the marked frequencies $L^j$ and $L^{j+1}$ the factors are $e^{-0.01}$ and $e^{-100}$.}

Indeed, write $D_L(U_k-U_{k-1})=\sum_\ell c_{k,\ell}e^{i\ell\theta}$. The comparison at the $j$th radius is
\begin{align*}
 g_L(r_je^{i\theta})&=1+\sum_{k=1}^n\sum_\ell c_{k,\ell}\,e^{-|\ell|s_j}e^{i\ell\theta},\\
 D_L U_j(\theta)&=1+\sum_{k=1}^j\sum_\ell c_{k,\ell}\,e^{i\ell\theta}.
\end{align*}
For a mode from step $k$, \eqref{band} gives the two error estimates
\begin{align*}
 k\le j:\quad &1-e^{-|\ell|s_j}\le|\ell|s_j
        \le 4N L^{k-j-1/2}\le 4N/\sqrt L,\\
 k> j:\quad &e^{-|\ell|s_j}\le \exp(-L^{k-j-1/2}/2)
        \le e^{-\sqrt L/2}.
\end{align*}
Write $C_0$ for one plus the sum of the absolute values of the Fourier coefficients of all increments $U_k-U_{k-1}$ on $\T^n$. This finite number depends on the data fixed before we choose $L$. It bounds both $|g_L|$ and $|D_LU_j|$.

Summing the two error estimates against the absolute coefficients gives
\begin{equation}
 \max_{j,\theta}|g_L(r_je^{i\theta})-D_LU_j(\theta)|
 \le C_0\big(4N/\sqrt L+e^{-\sqrt L/2}\big)=:C_0\varepsilon_L .
 \label{sample}
\end{equation}
At $j=0$ this recovers the initial value $1$, and at $j=n$ the full boundary polynomial, up to the error in \eqref{sample}. Though all radii tend to one, they sample different stages.


\subheading{THE MEASURE}{4.3}{Collecting the payments on circles}
Each time $j$ now has a radius $r_j$. The coefficient $a_j$ of the payment became $d_j$ after Fej\'er averaging. On the circle of radius $r_j$ it becomes
\[
 B_j(\theta)=D_Ld_j(\theta)=w_j\prod_{k=1}^jA(L^k\theta).
\]
On the circle of radius $r_j$, the logarithm in \eqref{defR} equals $s_j$. To recover $B_j$ after multiplication by this logarithm, we put
\[
 \dd\alpha_{L,j}(r_je^{i\theta})=\frac{B_j(\theta)}{s_j}\dd\sigma(\theta),
 \qquad \alpha_L=\sum_{j=0}^n\alpha_{L,j}.
\]
This choice also fixes the potential at the origin. Indeed, by \eqref{means},
\[
 G\alpha_L(0)=\sum_{j=0}^n\int_\T s_j\frac{B_j}{s_j}\dd\sigma
 =\sum_{j=0}^n\E d_j=1 .
\]
The two numerators now have the same coefficients,
\begin{align*}
 \R_{\alpha_L}(g_L)&=\sum_{j=0}^n\int_\T B_j(\theta)|g_L(r_je^{i\theta})|^2\dd\sigma(\theta),\\
 R_{n,N}&=\sum_{j=0}^n\int_\T B_j(\theta)|D_LU_j(\theta)|^2\dd\sigma(\theta).
\end{align*}
Using $\big||x|^2-|y|^2\big|\le (|x|+|y|)|x-y|$ and \eqref{sample}, we obtain
\begin{align}
 |\R_{\alpha_L}(g_L)-R_{n,N}|
 &\le\sum_{j=0}^n\int_\T B_j\left||g_L(r_je^{i\theta})|^2-|D_LU_j|^2\right|\dd\sigma\notag\\
 &\le 2C_0^2\varepsilon_L\sum_{j=0}^n\int_\T B_j\dd\sigma
 =2C_0^2\varepsilon_L .\label{reward}
\end{align}

\lead{What remains to be proved.}
The Green potential at the origin is exactly one, since
the integral of $\sum_j B_j$ is one. At a single angle,
however, this sum can exceed one, as illustrated in
Figure~5. We must therefore understand how the Green
kernel averages the contributions of the individual
circles in order to establish the uniform bound
$G\alpha_L\leq 1+o(1)$ throughout the disk.

\begin{center}
\begin{tikzpicture}[x=1cm,y=1cm,font=\small]
 \draw[slate,thin] (0,2.38)--(0,0)--(9.4,0);
 \draw[ruleblue,dashed] (0,1.5)--(9.4,1.5);
 \node[left,slate] at (0,1.5) {$1$};
 \node[left,slate] at (0,0) {$0$};
 \node[below,slate] at (0,0) {$0$};
 \node[below,slate] at (2.35,0) {$\pi/12$};
 \node[below,slate] at (9.4,0) {$\pi/3$};
 \node[below,slate] at (5.0,0) {$\theta$};
 \draw[copper,thick] (0,.75)--(9.4,.75);
 \draw[teal,thick,domain=0:1,samples=90,variable=\x]
 plot ({9.4*\x},{1.5*(.5+.5*(.5+sin(360*\x)/pi))});
 \draw[ink,very thick,domain=0:1,samples=220,variable=\x]
 plot ({9.4*\x},{1.5*(.5+(.5+sin(360*\x)/pi)*(1+sin(2160*\x)/pi))});
 \draw[slate,densely dotted] (2.35,0)--(2.35,1.97746);
 \fill[ink] (2.35,1.97746) circle(2pt);
 \foreach \y/\col/\lab in {1.91/ink/{B_0+B_1+B_2},1.16/teal/{B_0+B_1},.41/copper/{B_0}}{
  \draw[\col,very thick] (9.75,\y)--(10.27,\y);
  \node[anchor=west,\col] at (10.29,\y) {$\lab$};}
\end{tikzpicture}
\end{center}
\vspace{-5pt}
\captext{5}{One period for $n=2$, $p=h=1/2$, $N=1$ and $L=6$. Here $A(t)=1/2+\sin(t)/\pi$. At $\theta=\pi/12$ the sum is $1+1/\pi$. The Green kernel averages these coefficients at different scales.}


\heading{THE GREEN KERNEL}{5}{The potential of a circle}{The potential of a circle}
For one source circle write
\[
 z=e^{-t+i\theta},\quad w=e^{-s+i\psi},\quad
 \beta=\theta-\psi,\quad a=|t-s|,\quad b=t+s .
\]
Let $\PP_u(\beta)=(1-e^{-2u})/|1-e^{-u+i\beta}|^2$ be the Poisson kernel at radius $e^{-u}$. We claim that
\begin{equation}
 G(z,w)=\frac12\int_{|t-s|}^{t+s}\PP_u(\beta)\dd u .
 \label{kernel}
\end{equation}
Indeed, factor $e^{-\min(t,s)}$ out of $|z-w|$. With $v(u)=\log|1-e^{-u+i\beta}|$,
\begin{align*}
 G(z,w)&=\min(t,s)+v(b)-v(a),\\
 v'(u)&=\operatorname{Re}\frac{e^{-u+i\beta}}{1-e^{-u+i\beta}}
 =\frac12\left(\operatorname{Re}\frac{1+e^{-u+i\beta}}{1-e^{-u+i\beta}}-1\right)
 =\tfrac12(\PP_u(\beta)-1).
\end{align*}
Since $(b-a)/2=\min(t,s)$, integration gives \eqref{kernel}. At $a=0$ we take the limit from above. For density $B(\psi)\dd\sigma(\psi)/s$ the contribution is therefore
\begin{equation}
 \K_{t,s}B(\theta)=\frac1{2s}\int_{|t-s|}^{t+s}(\PP_u*B)(\theta)\dd u .
 \label{operator}
\end{equation}
\begin{center}
\begin{tikzpicture}[x=1cm,y=1cm,font=\small,>=Stealth]
 \draw[slate,line width=.7pt] (0,0) circle (1.62);
 \pgfmathsetmacro{\outerr}{1.62*exp(-.32)}
 \pgfmathsetmacro{\innerr}{1.62*exp(-.64)}
 \draw[copper,line width=1.35pt] (0,0) circle (\outerr);
 \draw[teal,line width=1.35pt] (0,0) circle (\innerr);
 \fill[ink] (0,0) circle (1.2pt);
 \draw[teal,thin] (0,0)--(124:\innerr);\fill[teal] (124:\innerr) circle (2.1pt);
 \draw[copper,thin] (0,0)--(-36:\outerr);\fill[copper] (-36:\outerr) circle (2.1pt);
 \node[teal,fill=white,inner sep=.3pt] at (-.28,.49) {$z$};
 \node[copper,fill=white,inner sep=.5pt] at (1.13,-.78) {$w$};
 \node[slate,anchor=west] at (2.1,1.09) {Source outside, $s<t$};
 \node[slate,anchor=west] at (2.1,-.55) {Source inside, $s>t$};
 \foreach \y/\p/\q/\m/\leftlab/\rightlab/\centerlab/\lengthlab in {.75/4.9/9.5/7.2/{t-s}/{t+s}/{t}/{2s},-.90/4.9/9.5/7.2/{s-t}/{s+t}/{s}/{2t}}{
   \draw[slate,->] (2.3,\y)--(11.45,\y);
   \draw[slate] (2.6,\y-.08)--(2.6,\y+.08);
   \node[below] at (2.6,\y-.02) {$0$};
   \draw[copper,line width=2.2pt] (\p,\y)--(\q,\y);
   \foreach \x in {\p,\q}{\draw[ink] (\x,\y-.1)--(\x,\y+.1);}
   \fill[teal] (\m,\y) circle(2pt);
   \node[below] at (\m,\y-.02) {$\centerlab$};
   \node[below] at (\p,\y-.02) {$\leftlab$};
   \node[below] at (\q,\y-.02) {$\rightlab$};
   \node[above,anchor=south east,copper] at (10.4,\y+.05) {length $\lengthlab$};
   \node[right] at (11.4,\y) {$u$};}
\end{tikzpicture}
\end{center}
\vspace{-5pt}
\captext{6}{The drawing has $t=2s$. The intervals on the right show both orders of the radii.}

\lead{The normalization.} Since $\PP_u*1=1$, the length of the interval gives
\[
 \K_{t,s}1=\frac{t+s-|t-s|}{2s}=\frac{\min(t,s)}s
 =\begin{cases}t/s,&t<s,\\1,&t\ge s.\end{cases}
\]
\lead{On the source circle.} Since $B\ge0$, Tonelli's theorem justifies angular integration first even when $s=t$. For $u>0$ the convolution is bounded by $\|B\|_\infty$. For a trigonometric polynomial $B$ it equals the finite sum
\[
 (\PP_u*B)(\theta)=\sum_\ell\widehat B(\ell)e^{-|\ell|u}e^{i\ell\theta}.
\]
The sum extends continuously to $u=0$. For instance, on the circle itself,
\[
 \K_{s,s}(e^{i\ell\,\cdot})(\theta)=e^{i\ell\theta}
 \begin{cases}
 1,&\ell=0,\\[2pt]
 (1-e^{-2|\ell|s})/(2|\ell|s),&\ell\ne0 .
 \end{cases}
\]
The endpoints in \eqref{operator} vary continuously with $t$. Thus the potential is continuous across the source circle.


\subheading{THE UNIFORM ESTIMATE}{5.1}{A uniform bound on the disk}
Fix $0\le j\le n$ and set $t=s_j$. At $r_je^{i\theta}$ we have
\[
 G\alpha_L(r_j e^{i\theta})=\sum_{i=0}^n\K_{t,s_i}B_i(\theta),
 \qquad B_i(\psi)=w_i\prod_{k=1}^i A(L^k\psi).
\]
\lead{Inner sources.} If $i<j$, then $s_i>t$ and $0\le B_i\le h$. By positivity,
\[
  \sum_{i<j}\K_{t,s_i}B_i
  \le \sum_{i<j} h\frac{t}{s_i}
  =h\sum_{k=1}^j L^{-k}\le\frac{h}{L-1}.
\]
\lead{The observation circle.} We have $\K_{t,t}B_j\le w_j\K_{t,t}1=w_j$. At $j=n$ this is one and there are no outer sources.

\lead{Outer sources.} Suppose $j<n$. At an active step in \eqref{budget}, the current coefficient is $h$, leaving $p$ for future steps. We recover this $p$ by averaging in the source angle.

For $i>j$, put $\Lambda=L^{j+1}$. Since $0\le A\le1$, before convolution we have
\[
 B_i(\psi)=\left(\prod_{k=1}^j A(L^k\psi)\right)Q_i(\Lambda\psi)
 \le Q_i(\Lambda\psi),\qquad
 Q_i(v)=w_i\prod_{a=0}^{i-j-1}A(L^av).
\]
The majorant is nonnegative, has period $2\pi/\Lambda$ and satisfies
\[
 \int_\T Q_i(\Lambda\psi)\dd\sigma(\psi)=\int_\T Q_i\dd\sigma=w_i p^{i-j}.
\]
Indeed, $\sum_a\nu_aL^a=0$ with $|\nu_a|\le N<L$ forces each $\nu_a=0$, as in Section~4.1. Each factor contributes its mean $p$.

Poisson averaging of $e^{ik\Lambda\psi}$ multiplies it by $e^{-|k|\Lambda u}$. Positivity and the maximum of the Poisson kernel at zero give
\begin{align*}
 (\PP_u*B_i)(\theta)
 &\le\big(\PP_u*[Q_i(\Lambda\,\cdot)]\big)(\theta)
 =(\PP_{\Lambda u}*Q_i)(\Lambda\theta)\\
 &\le\PP_{\Lambda u}(0)\int_\T Q_i\dd\sigma
 =\left(1+\frac{2}{e^{\Lambda u}-1}\right)w_ip^{i-j}.
\end{align*}
Since $s_i\le t/L$, for every $u\in[t-s_i,t+s_i]$ we have
\[
 \Lambda u\ge L^{j+1}t(1-1/L)=(1-1/L)\sqrt L=:a_L.
\]
The interval has length $2s_i$. For $j<n$, averaging and summing give
\[
 \sum_{i>j}\K_{t,s_i}B_i
 \le\left(1+\frac{2}{e^{a_L}-1}\right)
 \underbrace{\left(h\sum_{k=1}^{n-j-1}p^k+p^{n-j}\right)}_{=\,p}.
\]
The error bound for each outer source is proportional to the mean of its majorant. Their errors sum to at most $2p/(e^{a_L}-1)$, independently of the number of steps.


\heading{COMPLETION OF THE PROOF}{6}{Normalization and the limits}{Normalization and the limits}
For $j<n$ the two main terms add to $h+p=1$. At $j=n$ the terminal circle contributes at most one. Thus the same bound holds on every source circle.

For fixed $L$ and $n$, the finitely many circles lie a positive distance from $0$ and $\T$. The potential is harmonic on the inner disk, including at $0$, and on each complementary annulus. It is continuous across the circles by Section~5 and extends continuously with value zero on $\T$. The maximum principle on each region gives
\begin{equation}
 \|G\alpha_L\|_\infty\le 1+\delta_L,\qquad
 \delta_L=\frac{h}{L-1}+\frac{2p}{\exp((1-1/L)\sqrt L)-1}
 \longrightarrow0 .\label{uniform}
\end{equation}
Although $G\alpha_L(0)=1$, the potential need not be bounded by one before rescaling. Set $\widetilde\alpha_L=\alpha_L/(1+\delta_L)$. This measure is admissible. By \eqref{reward}, \eqref{uniform} and \eqref{fejer},
\begin{align*}
 \frac{\R_{\widetilde\alpha_L}(g_L)}{\|g_L^*\|_2^2}
 &=\frac{\R_{\alpha_L}(g_L)}{(1+\delta_L)F_{n,N}}\\
 &\xrightarrow[L\to\infty]{}\frac{R_{n,N}}{F_{n,N}}
 \xrightarrow[N\to\infty]{}\frac{R_n}{F_n}.
\end{align*}
Both denominators $F_{n,N}$ and $F_n$ are at least one since $\E U_n=\E X_n=1$. We let $L$ tend to infinity first because $C_0$ in \eqref{sample} can depend on $n$ and $N$.

\lead{Smooth measures.} For each fixed example convolve $\widetilde\alpha_L$ in the plane with a nonnegative smooth radial probability density $\eta_\tau$ supported in $|w|<\tau$. Take $\tau$ smaller than the distances of the circles to zero and to $\T$. By the mean inequality for the superharmonic function $G(z,\cdot)$,
\[
 G(\eta_\tau*\widetilde\alpha_L)(z)
 =\iint G(z,w+v)\eta_\tau(v)\dd A(v)\dd\widetilde\alpha_L(w)
 \le G\widetilde\alpha_L(z)\le1 .
\]
The integrand in \eqref{defR} is continuous near the circles, so the quotient converges to the unsmoothed quotient as $\tau\downarrow0$.

Given $\varepsilon>0$, choose $h$ small and $n$ large by \eqref{ratio}, then $N$ large, then $L$ large and finally $\tau$ small. With each error below $\varepsilon/5$, the harmonic quotient exceeds $4-\varepsilon$ and the analytic quotient exceeds $e-\varepsilon$.\hfill$\square$

\lead{AI disclosure.} We suggested using frequency modulation to transfer the mechanism behind the sharp dyadic examples to the disk. OpenAI’s ChatGPT developed the construction of the near-extremizers, the radial sampling argument and the proof of the uniform Green potential estimate, and prepared the initial manuscript.

\vspace{3pt}
\pdfbookmark[1]{References}{refs}
{\large\bfseries\color{ink}References\par}
\begingroup\footnotesize\raggedright\setlength{\parskip}{3.2pt}
\bibentry{Bou}{B}{J. Bourgain, \emph{Some remarks on Banach spaces in which martingale difference sequences are unconditional}, Ark. Mat. \textbf{21} (1983), 163--168.}
\bibentry{FP}{FP}{J. Fladung and S. Petermichl, \emph{The optimal bound $e$ in a dyadic version of Uchiyama's Lemma}, \arx{2509.09491}.}
\bibentry{PTW}{PTW}{S. Petermichl, S. Treil and B. D. Wick, {\emph{Carleson potentials and the reproducing kernel thesis for embedding theorems}}, Illinois J. Math. \textbf{51} (2007), 1249--1263.}
\bibentry{TW}{TW}{S. Treil and B. D. Wick, {\emph{The matrix-valued $H^p$ corona problem in the disk and polydisk}}, J. Funct. Anal. \textbf{226} (2005), 138--172.}
\bibentry{VV}{VV}{V. Vasyunin and A. Volberg, \emph{Monge--Amp\`ere equation and Bellman optimization of Carleson embedding theorems}, \arx{0803.2247}.}
\endgroup
\end{document}